\documentclass[12pt,reqno]{amsart}
\usepackage[margin=1in]{geometry}
\usepackage{amsmath,amssymb,amsthm,mathtools}
\usepackage[T1]{fontenc}
\usepackage[hidelinks]{hyperref}
\usepackage{microtype}
\newcommand{\C}{\mathbb C}
\newcommand{\Z}{\mathbb Z}
\newcommand{\R}{\mathbb R}
\DeclareMathOperator{\height}{ht}
\newcommand{\s}{\mathfrak s}
\newcommand{\g}{\mathfrak g}
\newcommand{\h}{\mathfrak h}
\newcommand{\n}{\mathfrak n}
\DeclareMathOperator{\ad}{ad}
\DeclareMathOperator{\rad}{rad}

\DeclareMathOperator{\Ann}{Ann}
\newtheorem{theorem}{Theorem}[section]
\newtheorem{lemma}[theorem]{Lemma}
\newtheorem{proposition}[theorem]{Proposition}
\newtheorem{corollary}[theorem]{Corollary}
\theoremstyle{definition}

\theoremstyle{remark}
\newtheorem{remark}[theorem]{Remark}
\numberwithin{equation}{section}
\title[Generators and defining relations for nonsymmetrizable Kac-Moody algebras]{Generators and defining relations for nonsymmetrizable Kac-Moody algebras}
\author[H. Chen]{Haibo Chen}
\address{School of Science, Jimei University, Xiamen, Fujian 361021, China}
\email{hypo1025@jmu.edu.cn}
\author[Y. Su]{Yucai Su}
\address{School of Science, Jimei University, Xiamen, Fujian 361021, China}
\email{yucaisu@jmu.edu.cn}
\author[Y. Yang]{Yong Yang}
\address{Department of Mathematics, Texas State University, San Marcos, Texas 78666, USA}
\email{yang@txstate.edu}
\date{}
\begin{document}
\begin{abstract}
We prove that for every integral generalized Cartan matrix of finite size, the Chevalley--Serre algebra coincides with its minimal contragredient quotient. The proof uses an exact colored tree to obtain positive contravariant forms from finite symmetric models, followed by a second-homology argument.
\end{abstract}
\maketitle

\section{Introduction}
\label{sec:draft-status}

All Lie algebras and representations are algebraic over $\C$.
For an integral generalized Cartan matrix $A=(a_{ij})$ of finite size, let
$\s(A)$ be its Chevalley--Serre algebra and let $\g(A)$ be its
minimal contragredient quotient. Write
\[
 I(A)=\ker\bigl(\s(A)\longrightarrow\g(A)\bigr).
\]
Their precise definitions, including the positive and negative parts, are
given in Section~\ref{sec:algebra-setup}.

\begin{theorem}
\label{thm:main}
The canonical map $\s(A)\longrightarrow\g(A)$ is injective.
\end{theorem}
It is well-known that determining generators and defining relations of an algebra is a fundamental problem.
For symmetrizable generalized Cartan matrices, the corresponding
defining-relations theorem is due to Gabber and Kac \cite{GK}; see also \cite[Theorem~9.11]{Kac}.  Whether the same conclusion holds for an
arbitrary nonsymmetrizable generalized Cartan matrix is the
long-standing general defining-relations problem; the possibility
of additional relations is discussed explicitly in
\cite[\S7.1]{Fang}. Theorem~\ref{thm:main} asserts that the
Serre relations are complete for every integral generalized
Cartan matrix of finite size.

The central construction is the exact colored tree of
Section~\ref{sec:colored-tree}. For distinct colors $i$ and $j$, every
vertex of color $j$ has exactly $-a_{ij}$ neighbors of color $i$.
Thus every finite
induced subforest has a symmetric simply laced Cartan matrix, while
the coloring retains the full directed Cartan data of $A$.  The
proof compares all words of bounded length with their evaluations
on one finite ball. The positive definite form on the symmetric target induces a positive
semidefinite Gram matrix on the evaluated source words, and the exact
neighbor counts make its lowering recursion identical to the source
recursion. Thus the tree transfers
positivity to the nonsymmetrizable algebra without requiring a
finite-rank symmetric model to carry the full source action.

The representation-theoretic ingredient in the tree argument is the
unitarity theorem for finite-rank symmetric
matrices \cite[Theorem~11.7(b)]{Kac}; see also
\cite[\S3.1, Theorem~1(b)]{KP}. The symmetric matrices need not be
of finite type. No defining-relations theorem, nor any simplicity
statement for maximal integrable modules, is assumed for the source
matrix. Remark~\ref{rem:kitchloo-comparison} discusses a published
nonunitarity assertion for nonsymmetrizable Kac--Moody groups and
clarifies the limited comparison with Proposition~\ref{prop:charge-unitary-cyclic}.
This issue is separate from the proof of Theorem~\ref{thm:main}.

The proof has five steps. Section~\ref{sec:colored-tree} constructs the
exact colored tree and its positive folding. Section~\ref{subsec:charge-operator-proof}
then compares the source Verma form with one finite symmetric model at
each height bound; the resulting Gram identity gives positive definite
forms on the simple lowest-weight quotients. Section~\ref{sec:coordinate-forms}
uses the fundamental modules to obtain a positive metric on $\g(A)^+$.
Sections~\ref{sec:ce-preliminaries} and \ref{sec:trace-bochner} compute
the two-chain Laplacian for this metric. If an additional relation first
appears in degree $\gamma$, the rank-one argument makes $\gamma$
antidominant, and the Bochner identity gives
\[
 \Delta_{2,\gamma}\geq 4\,\mathrm{Id}.
\]
Thus $H_2(\g(A)^+,\C)_\gamma=0$. In that first relation degree the
Serre algebra and its quotient have the same two- and three-chain
spaces, so a boundary in the quotient lifts to the Serre algebra and
forces the relation to vanish. Section~\ref{sec:completion} carries out
this final contradiction.

Our Hermitian forms are linear in the first argument. Real Cartan
functionals are extended complex linearly. The linear
Chevalley anti-involution is
\[
 \tau(e_i)=f_i,\qquad \tau(f_i)=e_i,\qquad \tau(h)=h.
\]
Conjugation $x\mapsto\overline x$ fixes the simple generators and
the real Cartan space. We write $x^*=\tau(\overline x)$, so
$[x,y]^*=[y^*,x^*]$. On universal enveloping algebras, $*$ is
extended as a conjugate-linear anti-automorphism. A dagger denotes
an operator adjoint.
All operator sums in the homology argument are finite on each homogeneous chain.

\section{The Serre algebra and a minimal counterexample}
\label{sec:algebra-setup}

The empty matrix gives the zero algebra, so assume that the finite
index set $I_0$ of $A=(a_{ij})$ is nonempty, with
$a_{ii}=2$, $a_{ij}\in\Z_{\leq0}$ for $i\ne j$, and
$a_{ij}=0$ if and only if $a_{ji}=0$.
Choose a real full realization, and write
$\h=\C\otimes_{\R}\h_{\R}$. Thus in
$(\h,\{\alpha_i\},\{h_i\})$,
the $\alpha_i$ and the $h_i$ are separately linearly independent,
and $\alpha_j(h_i)=a_{ij}$, with
$\dim\h=2|I_0|-\operatorname{rank}A$. Set
$\h'=\sum_{i\in I_0}\C h_i$ for the span of the simple coroots.
Let $Q=\bigoplus_i\Z\alpha_i$ and
$Q_+=\bigoplus_i\Z_{\geq0}\alpha_i$. For
$m=\sum_i m_i\alpha_i\in Q_+$, write
$\height(m)=\sum_i m_i$ and
$\operatorname{supp}m=\{i:m_i>0\}$.
The order on $Q$ is defined by $\alpha\leq\beta$ if
$\beta-\alpha\in Q_+$, with strict inequality when
$\alpha\ne\beta$. A real weight $\nu$ is antidominant if
$\nu(h_i)\leq0$ for every $i$.

The algebra $\s(A)$ has generators $\h,e_i,f_i$ and relations
\begin{align*}
 [h,h']&=0,&
 [h,e_i]&=\alpha_i(h)e_i,&
 [h,f_i]&=-\alpha_i(h)f_i,\\
 [e_i,f_j]&=\delta_{ij}h_i,&
 (\ad e_i)^{1-a_{ij}}e_j&=0,&
 (\ad f_i)^{1-a_{ij}}f_j&=0\quad(i\ne j).
\end{align*}
Its formal root grading assigns degrees $\alpha_i,-\alpha_i,0$
to $e_i,f_i,\h$, respectively.

We shall use the triangular decomposition
\begin{equation}\label{eq:triangular}
\s(A)=\s(A)^-\oplus\h\oplus\s(A)^+.
\end{equation}
Here $\s(A)^+$ is the free Lie algebra on the $e_i$ modulo the
positive Serre ideal, and similarly for $\s(A)^-$. This statement
is independent of the defining-relations question. Indeed, in the
universal Chevalley algebra the positive and negative parts are free,
while mixed brackets are governed by $[e_i,f_j]=\delta_{ij}h_i$
and the Cartan relations. It is enough to show that the positive Serre
ideal is stable under every negative simple generator; the negative
case then follows from the anti-involution. Fix $i\ne j$, let
$m=1-a_{ij}$, and consider $r_{ij}=(\ad e_i)^m e_j$. The rank-one identity gives
\[
 [f_i,r_{ij}]
 =-m(a_{ij}+m-1)(\ad e_i)^{m-1}e_j=0.
\]
For $k\notin\{i,j\}$, the bracket $[f_k,r_{ij}]$ is zero
because $f_k$ commutes with both $e_i$ and $e_j$. For $k=j$,
it is $(\ad e_i)^m(-h_j)$. This vanishes when $m\geq2$;
when $m=1$, one has $a_{ij}=a_{ji}=0$, so it also vanishes.
Thus every positive Serre vector is killed by every $f_k$.

The ideal that these vectors generate in the free positive
algebra is stable under the Cartan, since its generators are
homogeneous. It is also stable under each $f_k$. Indeed,
induction on the number of positive brackets, using
\[
 [f_k,[e_l,z]]=[[f_k,e_l],z]+[e_l,[f_k,z]],
\]
reduces this assertion to Cartan stability and the vanishing
just proved. Hence it is a full ideal still contained in the
positive part. The negative argument is identical under the
anti-involution. Quotienting by these two ideals leaves the
Cartan embedded and yields
\eqref{eq:triangular}. This is the standard triangular argument in
\cite[Chapter~1]{Kac}; it does not assume that the remaining
Cartan-disjoint ideal vanishes.

All nonzero formal degrees of $\s(A)$ belong to
$Q_+\setminus\{0\}$ or its negative, and each homogeneous component
is finite dimensional. Every ideal is graded. In fact, a given
vector has finitely many homogeneous components, and the
corresponding weights are distinct on the full Cartan. Choose
$h\in\h$ on which those finitely many weights take distinct
values. Lagrange interpolation in $\ad h$ isolates each
component. An ideal is stable under these polynomials, so it
contains every homogeneous component of each of its elements.

Let $I(A)$ be the sum of all ideals meeting $\h$ trivially.
The preceding grading shows that this sum still has zero
degree-zero component, so it is the unique maximal such ideal.
Define
\[
 \g(A)=\s(A)/I(A).
\]
Let $\g(A)^+$ and $\g(A)^-$ denote the images of $\s(A)^+$ and
$\s(A)^-$ in this quotient. Thus
$\g(A)=\g(A)^-\oplus\h\oplus\g(A)^+$.
The positive and negative Serre ideals are already Cartan-disjoint
in the universal Chevalley algebra. Consequently this quotient is
also its conventional minimal contragredient quotient. Write
$I(A)=I(A)^+\oplus I(A)^-$.
Both summands are separately full ideals. For example, bracketing
a positive component with $f_i$ either remains positive or has
a degree which is absent; a Cartan component could arise only
from degree $\alpha_i$, but that component cannot belong to $I(A)$
because $[e_i,f_i]=h_i\ne0$.
Conjugation and the anti-involution preserve $I(A)$ by maximality.
Thus $\g(A)$ inherits the real Chevalley form, and the
anti-involution exchanges the positive and negative ideals.

\begin{lemma}\label{lem:primitive-first-relation}
If $I(A)\ne0$, there is a nonzero $x\in I(A)^+_\gamma$ of least
positive height. It satisfies
\[
 [f_i,x]=0,\qquad \gamma(h_i)\leq0\quad\text{for all }i.
\]
\end{lemma}
\begin{proof}
By the anti-involution, a nonzero component of least height may be
assumed positive. For such an element, every bracket with a simple
negative generator belongs to the ideal and either has smaller
positive height, lies in the Cartan, or has a formal degree that does
not occur. Hence every such bracket is zero.

The adjoint action of every $e_i$ is locally nilpotent on $\s(A)$.
It is locally nilpotent on each defining generator by the Serre,
mixed, and Cartan relations. The derivation rule then proves
local nilpotence on each finite Lie word.
Let $r$ be maximal with $(\ad e_i)^r x\ne0$, and set
$\lambda=\gamma(h_i)$. Since $[f_i,x]=0$, the rank-one identity gives
\[
 (\ad f_i)(\ad e_i)^{r+1}x
 =-(r+1)(\lambda+r)(\ad e_i)^r x.
\]
The left side is zero, so $\lambda=-r\leq0$.
\end{proof}

\section{The exact colored-tree construction}
\label{sec:colored-tree}

Write $w_{ij}=-a_{ij}$ for $i\ne j$, and let $c(v)$ denote the
color of a tree vertex $v$. The color graph has vertex set
$I_0$ and an edge between $i$ and $j$ when $a_{ij}<0$.
The matrix is connected when this graph is connected.
For a connected matrix, construct a
rooted colored tree $T$ as follows. Choose any color for the root.
A root of color $j$ receives $w_{ij}$ distinct children of color
$i$ for each $i\ne j$. At a nonroot vertex of color $j$ with
parent of color $k$, add $w_{ij}$ children of color $i$ when
$i\ne j,k$, and $w_{kj}-1$ children of color $k$. There are no
children of color $j$. The parent edge was added because
$w_{jk}>0$; the symmetric zero pattern gives $w_{kj}>0$, so
the remaining number $w_{kj}-1$ is nonnegative. All newly added
vertices are distinct. The resulting graph has no cycles and is
locally finite. Every vertex has the required neighbors, namely
\[
 \#\{u\sim v:c(u)=i\}=w_{ij}\qquad(c(v)=j,\ i\ne j).
\]
The coloring is proper. Every color occurs because any path in
the connected color graph can be followed through neighbors in
$T$: a vertex of color $j$ has at least one neighbor of every
color $i$ with $w_{ij}>0$.

The use of an infinite tree is essential in the nonsymmetrizable case.
If a finite exact colored graph had $N_i>0$ vertices of color $i$,
counting edges between two colors would give
$N_jw_{ij}=N_iw_{ji}$, and hence
$N_j a_{ij}=N_i a_{ji}$. Then $d_i=1/N_i$ would satisfy
$d_i a_{ij}=d_j a_{ji}$, making $A$ symmetrizable. Finite balls
avoid this restriction because exact neighbor counts are used only at
vertices whose neighbors remain in the ball.

For disconnected $A$, take the disjoint union of the component trees.
The arguments below and the final proof apply componentwise. The finite
graphs used below are induced subforests of this disjoint union; their
symmetric matrices may therefore be block diagonal.

For a finite vertex set $D$, let $N(D)$ be the set of vertices
adjacent to a vertex of $D$. For a finite induced subforest $S$, let
$Q_S=\bigoplus_{v\in S}\Z\varepsilon_v$ be its formal root lattice,
where $\varepsilon_v$ is the simple root attached to $v$. The coloring
defines the homomorphism
\[
 p_S:Q_S\longrightarrow Q,\qquad
 p_S\!\left(\sum_{v\in S}\gamma_v\varepsilon_v\right)
 =\sum_{v\in S}\gamma_v\alpha_{c(v)}.
\]
When $S$ is fixed, we write $p=p_S$. All degrees considered below have
finite support.

For a finite induced subforest $S$, let $B_S$ be its symmetric
simply laced generalized Cartan matrix: its diagonal entries are
$2$, and an off-diagonal entry is $-1$ for adjacent vertices
and $0$ otherwise. Let $\n^+(B_S)$ denote
the positive part of the corresponding Serre algebra. The assignment
\begin{equation}\label{eq:positive-folding}
e_i\longmapsto\sum_{\substack{v\in S\\c(v)=i}}e_v
\end{equation}
defines a homomorphism of positive Serre algebras. The reason is
combinatorial: for a vertex of color $j$, only its color-$i$
neighbors can act nontrivially, and there are at most $w_{ij}$ of
them. Distinct vertices of the same color are not adjacent, so their
generators, and hence their adjoint operators, commute.

Fix a vertex $v$ of color $j\ne i$. Among the color-$i$ vertices in
$S$, only the neighbors of $v$ can contribute to
$(\ad\sum_{c(u)=i}e_u)^{1+w_{ij}}e_v$; a nonneighbor kills $e_v$
and can be commuted past the other color-$i$ adjoints. Thus every
product of $1+w_{ij}$ contributing adjoints repeats some neighbor
$u$. Commuting the two copies next to $e_v$ reduces the product to
the simply laced Serre relation $(\ad e_u)^2e_v=0$. Summing over the color-$j$ vertices proves
the source relation $(\ad e_i)^{1-a_{ij}}e_j=0$ under
\eqref{eq:positive-folding}. Only an upper bound on neighbor
counts is used here, so the boundary of $S$ causes no difficulty.

For $m\in Q_+\setminus\{0\}$ and $x,y\in\s(A)_m$, define the
coordinate forms by
\[
[x,y^*]=\sum_i B_{i,m}(x,y)h_i.
\]
The bracket lies in the Cartan, and its expansion uses only
simple coroots in the support of $m$: both inputs are Lie words
in those simple generators, and mixed Chevalley reduction stays
in their subalgebra. The forms are Hermitian because applying
$*$ to the bracket exchanges $x,y$. In particular
$B_{i,m}=0$ when $m_i=0$.
They descend to $\g(A)_m$: changing an argument by $I(A)$ changes
the bracket by an element of $I(A)\cap\h=0$.

\section{Finite tree models and contravariant positivity}
\label{subsec:charge-operator-proof}

\subsection{The source form and the symmetric target}
Let $\lambda\in\h_{\R}^*$ satisfy
$\lambda_i=\lambda(h_i)\in\Z_{\geq0}$ for every $i$.
The one-dimensional module $\C_{-\lambda}$ for
$\h\oplus\s(A)^-$ is defined by letting $\s(A)^-$ act as zero
and $h\in\h$ act as $-\lambda(h)$. By
\eqref{eq:triangular}, the lowest-weight Verma module is
\[
 V_\lambda=U(\s(A))\otimes_{U(\h\oplus\s(A)^-)}\C_{-\lambda},
 \qquad v_\lambda=1\otimes1.
\]
Multiplication identifies $V_\lambda$, as a graded vector space,
with $U(\s(A)^+)$. Its component of degree $m\in Q_+$ has
Cartan weight $-\lambda+m$, and its degree-zero component is
$\C v_\lambda$.

Relative to the PBW order
$U(\s(A)^+)U(\h)U(\s(A)^-)$, let
$\mathrm{HC}_-:U(\s(A))\to U(\h)$ be the projection with kernel
\[
 \s(A)^+U(\s(A))+U(\s(A))\s(A)^-.
\]
If $\chi_{-\lambda}:U(\h)\to\C$ is evaluation at $-\lambda$,
the normalized contravariant Hermitian form on $V_\lambda$ is
\[
 H_\lambda(Pv_\lambda,Qv_\lambda)
 =\chi_{-\lambda}\bigl(\mathrm{HC}_-(Q^*P)\bigr),
 \qquad P,Q\in U(\s(A)^+).
\]
The anti-involution preserves $U(\h)$ and interchanges the two
subspaces in the displayed kernel. Since $\lambda$ is real, this formula is
Hermitian. Moving a generator across the product $Q^*P$ gives
contravariance; in particular,
\[
 H_\lambda(e_i u,z)=H_\lambda(u,f_i z),
 \qquad H_\lambda(v_\lambda,v_\lambda)=1.
\]
Every real Cartan element is selfadjoint. Distinct degrees are
orthogonal: their weights are distinct on the full real Cartan,
so selfadjointness separates them. None of these assertions uses
positivity or identifies $\s(A)$ with $\g(A)$.

Choose a finitely supported function $\mu:T\to\Z_{\geq0}$
such that
\[
 \sum_{c(v)=i}\mu_v=\lambda_i\qquad(i\in I_0).
\]
Such a function exists because every color occurs in $T$.
Let $\operatorname{supp}\mu=\{v\in T:\mu_v\ne0\}$. Let $D_0$ be a
finite nonempty vertex set containing $\operatorname{supp}\mu$, and fix
an integer $d\geq0$.
Throughout the proof for this $d$, let $S$ be the induced
subforest consisting of all vertices at distance at most $d$
from $D_0$. Local finiteness of $T$ implies that $S$ is finite.
If $\mu=0$, any finite nonempty $D_0$ may be used.

The target lowest weight is chosen so that its simple-coroot values
reproduce the charges $\mu_v$. Take a full real realization of the
symmetric matrix $B_S$. Its simple coroots $h_v$, $v\in S$, are
linearly independent, even when $B_S$ is singular. The coordinate
functionals on their span therefore extend to real functionals
$\varpi_v$ on the full Cartan space, with
$\varpi_v(h_u)=\delta_{vu}$. Set
\[
 \Lambda_S=\sum_{v\in S}\mu_v\varpi_v.
\]
Let $L_{B_S}(\Lambda_S)$ be the
 simple integrable highest-weight
$\g(B_S)$-module of highest weight $\Lambda_S$. Apply the Chevalley
automorphism $e_v\mapsto f_v$, $f_v\mapsto e_v$, $h\mapsto-h$
to obtain a simple integrable lowest-weight module $L_S$.
Its nonzero lowest vector $v_S$ satisfies
\[
 f_vv_S=0,\qquad h_vv_S=-\mu_vv_S.
\]
The symmetric unitarity theorem
\cite[\S3.1, Theorem~1(b)]{KP}, equivalently
\cite[Theorem~11.7(b)]{Kac}, gives a positive definite
contravariant Hermitian form on $L_S$. Normalize it by
$\langle v_S,v_S\rangle=1$. For an operator $X$ on $L_S$, write
$X^\dagger$ for its adjoint with respect to this Hermitian form. The theorem applies to every
symmetric generalized Cartan matrix of finite size; it requires
neither finite type nor nonsingularity. It also applies when
$B_S$ is disconnected.

Define the finite sums
\[
 E_i^S=\sum_{\substack{v\in S\\c(v)=i}}e_v,
 \qquad F_i^S=\sum_{\substack{v\in S\\c(v)=i}}f_v,
 \qquad H_i^S=\sum_{\substack{v\in S\\c(v)=i}}h_v.
\]
Set $E^S=(E_i^S)_{i\in I_0}$. For a noncommutative polynomial or
word $P=P(e_i)$ in the source generators, $P(E^S)$ means the result of
substituting $E_i^S$ for every occurrence of $e_i$. Then
$(E_i^S)^\dagger=F_i^S$, $F_i^Sv_S=0$, and
$H_i^Sv_S=-\lambda_i v_S$. Let $(V_\lambda)_{\leq d}$ be
the sum of the components of total height at most $d$.
The positive folding homomorphism \eqref{eq:positive-folding}
extends to a unital homomorphism of universal enveloping algebras.
Composing it with the action on $v_S$ gives the well-defined
linear map
\[
 \Phi_d:(V_\lambda)_{\leq d}\longrightarrow L_S,
 \qquad \Phi_d(Pv_\lambda)=P(E^S)v_S.
\]
This construction uses the vector-space identification
$V_\lambda=U(\s(A)^+)$. It therefore respects all relations
among source words before any assertion about the form or its
radical. In particular, $\Phi_d(v_\lambda)=v_S\ne0$.

\subsection{The Gram identity}
\begin{lemma}\label{lemma:finite-ball-gram}
For all $u,z\in(V_\lambda)_{\leq d}$,
\begin{equation}\label{eq:finite-ball-gram}
 H_\lambda(u,z)=\langle\Phi_d u,\Phi_d z\rangle.
\end{equation}
Consequently $H_\lambda$ is positive semidefinite on $V_\lambda$.
\end{lemma}
\begin{proof}
The proof rests on the support estimate and lowering formula below,
followed by induction on pairs of words. The choices of $\mu$,
$D_0$, $S$, and $L_S$ remain fixed.

\emph{Support of vertex words.}
Suppose that a vertex monomial
$e_{u_1}\cdots e_{u_k}v_S$, with $1\leq k\leq d$, is nonzero.
We claim that each $u_r$ has distance at most $k-1$ from $D_0$.
For $k=1$, rank-one integrability gives $e_uv_S=0$ when
$\mu_u=0$. Thus a nonzero one-letter word is supported in
$\operatorname{supp}\mu\subseteq D_0$.

For the induction step, its suffix
$e_{u_2}\cdots e_{u_k}v_S$ is nonzero, since a zero suffix would
make the whole word zero. Let $D=\{u_2,\ldots,u_k\}$ be the
set of vertices occurring in this suffix. If
\[
 u_1\notin\operatorname{supp}\mu\cup D\cup N(D),
\]
then $e_{u_1}$ commutes with every letter in the suffix: the
vertices are distinct and not adjacent in the simply laced
target. Moving $e_{u_1}$ to the right would give $e_{u_1}v_S=0$,
a contradiction. Hence $u_1$ lies in the displayed union.
The induction hypothesis places $D$ within distance $k-2$ of
$D_0$, so every vertex of $D\cup N(D)$ is within distance
$k-1$. This proves the claim. In particular, every neighbor
in $T$ of a vertex in such a word belongs to $S$.

\emph{Cartan eigenvalues.}
Consider a nonzero vertex monomial of target degree
$\eta=\sum_u\eta_u\varepsilon_u$ and length at most $d$.
Write $p(\eta)=m=\sum_jm_j\alpha_j$. If $u$ occurs in this
monomial, all its neighbors are in $S$. Therefore
\[
 \sum_{\substack{v\in S\\c(v)=i}}(B_S)_{vu}
 =a_{i,c(u)}.
\]
For $i=c(u)$, the sum is $2$, since the only contribution is
the diagonal entry and vertices of the same color are not
adjacent. For $i\ne c(u)$, it is minus the number of color-$i$
neighbors of $u$, namely $-w_{i,c(u)}=a_{i,c(u)}$.
It follows that the eigenvalue of $H_i^S$ on this monomial is
\[
 -\lambda_i+
 \sum_u\eta_u\sum_{\substack{v\in S\\c(v)=i}}(B_S)_{vu}
 =-\lambda_i+\sum_j a_{ij}m_j.
\]
Every nonzero vertex monomial in a fixed color word has the
same color degree. Thus $H_i^S$ acts on the entire evaluated
color word by this scalar, even when some of its vertex monomials vanish
or cancel. The empty word has eigenvalue $-\lambda_i$, so the
same assertion covers suffixes of length zero.

\emph{The lowering formula.}
The mixed Chevalley relations give
$[F_i^S,E_j^S]=-\delta_{ij}H_i^S$ on $L_S$. For a word of
length $k\leq d$, commuting $F_i^S$ to the right gives
\begin{align*}
 F_i^S E_{j_1}^S\cdots E_{j_k}^S v_S
 =-\sum_{\substack{1\leq r\leq k\\j_r=i}}
 E_{j_1}^S\cdots E_{j_{r-1}}^S H_i^S
 E_{j_{r+1}}^S\cdots E_{j_k}^S v_S.
\end{align*}
The last term from moving $F_i^S$ through every letter is zero
because $F_i^Sv_S=0$. In the $r$th summand, $H_i^S$ acts on
the suffix to its right. The eigenvalue just computed gives
\begin{equation}\label{eq:finite-lowering-recursion}
\begin{split}
 F_i^S E_{j_1}^S\cdots E_{j_k}^S v_S
 ={}&\sum_{\substack{1\leq r\leq k\\j_r=i}}
 \left(\lambda_i-\sum_{s>r}a_{ij_s}\right)\\[-2pt]
 &\hspace{6mm}\cdot E_{j_1}^S\cdots
       \widehat{E_{j_r}^S}\cdots E_{j_k}^S v_S.
\end{split}
\end{equation}
Here the hat means that only the indicated letter is omitted;
the order of the other letters is unchanged. In the source,
commuting $f_i$ through the corresponding word and using
$h_iv_\lambda=-\lambda_i v_\lambda$ gives
\[
 f_i e_{j_1}\cdots e_{j_k}v_\lambda
 =\sum_{\substack{1\leq r\leq k\\j_r=i}}
 \left(\lambda_i-\sum_{s>r}a_{ij_s}\right)
 e_{j_1}\cdots\widehat{e_{j_r}}\cdots e_{j_k}v_\lambda.
\]
Thus \eqref{eq:finite-lowering-recursion} has exactly the source
coefficients. Equivalently, for every
$w\in(V_\lambda)_{\leq d}$,
\[
 F_i^S\Phi_d(w)=\Phi_d(f_iw).
\]
Every subsequent lowering removes a letter. All suffixes needed below
therefore remain within the same bound $d$.

\emph{Pairings of formal words.}
For a formal word $P=i_1\cdots i_p$, write
\[
 P_A=e_{i_1}\cdots e_{i_p}v_\lambda,
 \qquad P_S=E_{i_1}^S\cdots E_{i_p}^Sv_S.
\]
The empty word gives $v_\lambda$ and $v_S$, respectively.
These symbols denote evaluations; no linear independence of
the resulting vectors is assumed. We prove
\[
 H_\lambda(P_A,Q_A)=\langle P_S,Q_S\rangle
\]
for every pair of words of lengths at most $d$, by induction
on the sum of their lengths.

If both words are empty, both pairings are $1$. If $P$ is
empty and $Q=jQ'$ is nonempty, adjointness gives
\[
 H_\lambda(v_\lambda,e_jQ'_A)
 =H_\lambda(f_jv_\lambda,Q'_A)=0,
 \qquad
 \langle v_S,E_j^SQ'_S\rangle
 =\langle F_j^Sv_S,Q'_S\rangle=0.
\]
Hermitian symmetry treats the case in which only $Q$ is empty.
These initial cases do not require a separate assertion about
orthogonality of target color degrees.

Now suppose that both words are nonempty. Write $P=iP'$ and
$Q=j_1\cdots j_q$. Let $Q^{\widehat r}$ denote the word
obtained by deleting its $r$th letter, and set
\[
 b_i(r,Q)=\lambda_i-\sum_{s>r}a_{ij_s}\in\R.
\]
By adjointness and \eqref{eq:finite-lowering-recursion},
\begin{align*}
 \langle P_S,Q_S\rangle
 &=\langle P'_S,F_i^SQ_S\rangle\\
 &=\sum_{r:j_r=i}b_i(r,Q)
          \langle P'_S,(Q^{\widehat r})_S\rangle\\
 &=\sum_{r:j_r=i}b_i(r,Q)
          H_\lambda(P'_A,(Q^{\widehat r})_A)\\
 &=H_\lambda(P'_A,f_iQ_A)
  =H_\lambda(P_A,Q_A).
\end{align*}
The third equality is the induction hypothesis: both words
in each pairing are shorter by one letter. All coefficients
are real, so their occurrence in the conjugate-linear second
argument introduces no change. If no $j_r$ equals $i$, both
sums are empty and equal zero. This completes the induction,
including words with zero evaluations or different degrees.

Finally, let $u=\sum_P a_PP_A$ and $z=\sum_Q b_QQ_A$ be
arbitrary finite word expressions in $(V_\lambda)_{\leq d}$.
The map $\Phi_d$ was already defined on this vector space.
Sesquilinearity and the identity for every pair of words give
\begin{align*}
 H_\lambda(u,z)
 &=\sum_{P,Q}a_P\overline{b_Q}\,
                   H_\lambda(P_A,Q_A)\\
 &=\sum_{P,Q}a_P\overline{b_Q}\,
                   \langle P_S,Q_S\rangle
  =\langle\Phi_d u,\Phi_d z\rangle.
\end{align*}
This proves \eqref{eq:finite-ball-gram}. Since every vector of
$V_\lambda$ lies in $(V_\lambda)_{\leq d}$ for some $d$,
the source form is positive semidefinite on the whole module.
\end{proof}

There is a useful consequence concerning relations among target
words. Let $H_{\lambda,d}$ be the restriction of $H_\lambda$
to $(V_\lambda)_{\leq d}$. Equation~\eqref{eq:finite-ball-gram}
implies
\[
 \ker\Phi_d=\rad H_{\lambda,d}
 =\rad H_\lambda\cap(V_\lambda)_{\leq d}.
\]
For the first equality, a vector in $\ker\Phi_d$ pairs to zero
with every vector in the restricted space. Conversely, a vector
in $\rad H_{\lambda,d}$ has image of norm zero, hence zero
image because the target form is positive definite. For the second equality, use the orthogonality of distinct source
degrees: a vector of height at most $d$ is already orthogonal to every
component of greater height. Thus the kernel equality follows from the
Gram identity itself; it does not require injectivity of $\Phi_d$, a
basis of the target module, or uniqueness of target word expressions.

The target used for a different bound $d$ may be different.
This causes no compatibility problem, because every comparison
computes the same form $H_\lambda$ defined on the source before
any target was chosen. The color sums need not give the full
source action on all of $L_S$. Only the bounded words and the
suffixes occurring in \eqref{eq:finite-lowering-recursion} are
used.

\subsection{The simple quotient}
\begin{proposition}\label{prop:charge-unitary-cyclic}
The simple lowest-weight module $L_A(-\lambda)$ for the Serre
algebra is integrable and has a positive definite contravariant
Hermitian form.
\end{proposition}
\begin{proof}
Let $R_\lambda=\rad H_\lambda$. Contravariance makes
$R_\lambda$ a submodule: if $u\in R_\lambda$, then
$H_\lambda(xu,z)=H_\lambda(u,x^*z)=0$ for every generator $x$
and every $z\in V_\lambda$. It is proper because the normalized
lowest vector has norm one.

We show that every proper submodule $N$ is contained in
$R_\lambda$. Since the full Cartan separates the weights, $N$ is graded.
If $N$ met the degree-zero component nontrivially, it would
contain $v_\lambda$ and hence the entire cyclic module. Thus
$N_0=0$. For homogeneous $z\in N_m$ and a positive word $P$
of degree $m$, contravariance gives
\[
 H_\lambda(z,Pv_\lambda)=H_\lambda(P^*z,v_\lambda)=0,
\]
because $P^*z\in N_0$. Pairings with other degrees vanish by
orthogonality. Since positive words span $V_\lambda$, we obtain
$z\in R_\lambda$, and therefore $N\subseteq R_\lambda$.
It follows that $R_\lambda$ is the unique maximal proper
submodule and $V_\lambda/R_\lambda=L_A(-\lambda)$ is simple.

By Lemma~\ref{lemma:finite-ball-gram}, $H_\lambda$ is positive
semidefinite. Cauchy--Schwarz for a semidefinite Hermitian form
shows that a vector of norm zero is orthogonal to every vector,
and hence belongs to its radical. Thus the induced form on
$L_A(-\lambda)$ is positive definite.

It remains to prove integrability. The rank-one relations imply
\[
 f_ie_i^kv_\lambda
 =k(\lambda_i-k+1)e_i^{k-1}v_\lambda.
\]
For $m=\lambda_i+1$, this gives $f_ie_i^mv_\lambda=0$.
Contravariance therefore yields
\[
 H_\lambda(e_i^mv_\lambda,e_i^mv_\lambda)
 =H_\lambda(e_i^{m-1}v_\lambda,f_ie_i^mv_\lambda)=0.
\]
Positive semidefiniteness implies
$e_i^{\lambda_i+1}v_\lambda\in R_\lambda$.

For any $P\in U(\s(A)^+)$, the derivation $\ad e_i$ is
locally nilpotent on $P$. Indeed, it is locally nilpotent on
each generator by the Serre relations, and the Leibniz rule
extends this to every finite product. Choose $M$ such that
$(\ad e_i)^rP=0$ for $r>M$. The identity
\[
 e_i^N P=\sum_{r=0}^N\binom Nr(\ad e_i)^r(P)e_i^{N-r}
\]
shows that $e_i^NPv_\lambda=0$ in the quotient whenever
$N\geq M+\lambda_i+1$: terms with $r>M$ vanish by the choice
of $M$, and the remaining terms contain
$e_i^{N-r}v_\lambda$ with $N-r\geq\lambda_i+1$.
Thus $e_i$ acts locally nilpotently on the quotient.
Each $f_i$ lowers total height by one and kills vectors after
enough repetitions. The simple quotient is therefore integrable.
The real full Cartan remains selfadjoint for its induced form.
\end{proof}

The Chevalley automorphism gives the corresponding highest-weight
statement. This proof concerns the simple quotient of the Verma
module. It does not identify the maximal integrable Serre module
with that simple quotient. This distinction is explicit in
\cite[\S2.8, p.~713]{Kumar1990} and
\cite[\S2.1 and the discussion after Lemma~3.3]{HK}.

\section{Coordinate forms and their radical}
\label{sec:coordinate-forms}

\begin{lemma}\label{lemma:normal-raising-operator}
Let $V=\bigoplus_{k\geq0}V_k$ have a positive definite Hermitian
form with orthogonal grades. Suppose that $X,Y$ are algebraic
operators with $Y=X^\dagger$, $XY=YX$, and, for some $r\in\Z_{>0}$,
$XV_k\subseteq V_{k+r}$ and $YV_k\subseteq V_{k-r}$.
Then $X=Y=0$.
\end{lemma}
\begin{proof}
We argue by induction on $k$, with negative grades understood to be zero.
If $X$ vanishes below grade $k$ and $v\in V_k$, then $XYv=0$.
Consequently
\[
 \|Yv\|^2=\langle XYv,v\rangle=0,
 \qquad
 \|Xv\|^2=\langle YXv,v\rangle
          =\langle XYv,v\rangle=0.
\]
Positive definiteness completes the induction.
\end{proof}

\begin{corollary}\label{cor:charge-operator-radical}
For every $m\in Q_+\setminus\{0\}$ the coordinate forms
$B_{i,m}$ are positive semidefinite and
\[
 \rad\!\left(\sum_i B_{i,m}\right)=I(A)_m.
\]
\end{corollary}
\begin{proof}
Recall that $\h'=\sum_i\C h_i$. Since the $h_i$ are linearly
independent, their real coordinate functionals extend to
$\h_{\R}$. Choose such extensions $\omega_i$, so
$\omega_i(h_j)=\delta_{ij}$. This choice does not require
the matrix $A$ to be invertible. Let $v_i=v_{-\omega_i}$ be
the normalized lowest vector of the positive definite module
$L_A(-\omega_i)$ from Proposition~\ref{prop:charge-unitary-cyclic}.
For $x\in\s(A)_m$, the element $x^*$ has negative degree
and kills $v_i$. Consequently
\[
 x^*xv_i=[x^*,x]v_i=-[x,x^*]v_i
 =\omega_i([x,x^*])v_i.
\]
Taking the inner product with $v_i$ gives
\[
 \|xv_i\|^2=\omega_i([x,x^*])=B_{i,m}(x,x).
\]
Thus each coordinate form is positive semidefinite.

Suppose $\sum_iB_{i,m}(x,x)=0$. Every summand is nonnegative,
so each is zero and $[x,x^*]=0$ in $\s(A)$. On each
$L_A(-\omega_i)$, the operators $X=x$ and $Y=x^*$ are adjoint,
commute, and change total height by $\pm\height(m)$.
Lemma~\ref{lemma:normal-raising-operator} shows that $x$
annihilates these finitely many modules. Let
\[
 K=\bigcap_i\Ann_{\s(A)}L_A(-\omega_i).
\]
The common annihilator $K$ is an ideal. To prove $K\cap\h=0$,
let $h\in K\cap\h$. Its action on each $v_i$ gives
$\omega_i(h)=0$. The vector $e_iv_i$ has norm one and hence
is nonzero. Since
\[
 h(e_iv_i)=(-\omega_i(h)+\alpha_i(h))e_iv_i,
\]
the fact that $h$ annihilates $e_iv_i$ gives $\alpha_i(h)=0$
for every $i$.

It remains only to show that the common annihilator has trivial
intersection with the full Cartan. Let
\[
 Z=\bigcap_i\ker\alpha_i,
\]
and write $n=|I_0|$ and $r=\operatorname{rank}A$. Independence of
the simple roots on the full Cartan gives $\dim Z=n-r$. On the
$n$-dimensional space $\h'$, their restrictions have rank $r$,
since their matrix on the coroot basis is the Cartan matrix, up to
transpose. Hence
\[
 \dim(Z\cap\h')=n-r=\dim Z,
\]
so $Z\subseteq\h'$. Thus $h\in\h'$, where the $\omega_i$ are the
dual coordinates, and $\omega_i(h)=0$ for all $i$ forces $h=0$.
Therefore $K\cap\h=0$ and $K\subseteq I(A)$ by maximality of the
Cartan-disjoint ideal. The zero-norm set of the sum is consequently
contained in $I(A)_m$.
Conversely, if $x\in I(A)_m$ and $y\in\s(A)_m$, then
$[x,y^*]\in I(A)\cap\h=0$, so every $B_{i,m}(x,y)$ is zero.
Positive semidefiniteness identifies the zero-norm set with the
radical and proves the assertion.
\end{proof}

\section{The metric on the homology complex}
\label{sec:ce-preliminaries}

From now on write $\g=\g(A)$ and $\g^\pm=\g(A)^\pm$ for the minimal
quotient and its positive and negative parts, and write $\n=\g^+$ for its
positive subalgebra. Choose a real functional $\rho$ on the
full Cartan with $\rho(h_i)=1$ for every $i$, and extend it
complex linearly. Such a functional exists because the
$h_i$ are independent. Its values on a complement to $\h'$
will not matter: every equal-degree bracket $[x,y^*]$ lies
in $\h'$.
Corollary~\ref{cor:charge-operator-radical} gives a positive
definite Hermitian form on each homogeneous root space:
\[
 \langle x,y\rangle=\rho([x,y^*])
 =\sum_i B_{i,\alpha}(x,y),\qquad x,y\in\n_\alpha.
\]
Distinct formal degrees are orthogonal. Thus the metric is
independent of the chosen extension of $\rho$ from $\h'$.
Give $C_q=\bigwedge^q\n$ its determinant metric, defined by
\[
 \langle x_1\wedge\cdots\wedge x_q,
         y_1\wedge\cdots\wedge y_q\rangle
 =\det\bigl(\langle x_r,y_s\rangle\bigr)_{r,s=1}^q,
\]
and let
$C_{q,\gamma}$ be its subspace of total root degree $\gamma$.
The boundary maps $d_2:C_2\to C_1$ and $d_3:C_3\to C_2$ are given by
\begin{align*}
 d_2(x\wedge y)&=[x,y],\\
 d_3(x\wedge y\wedge z)
 &=[x,y]\wedge z-[x,z]\wedge y+[y,z]\wedge x.
\end{align*}
Jacobi gives $d_2d_3=0$. Each $C_{q,\gamma}$ is finite
dimensional: every root factor lies in the finite componentwise
box between $0$ and $\gamma$, and each root space is finite
dimensional. For these chain metrics, $^\dagger$ again denotes the Hermitian adjoint.
Thus the adjoints $\delta_1=d_2^\dagger$ and
$\delta_2=d_3^\dagger$ act on the
algebraic graded spaces. Write
$\Delta_2=d_3\delta_2+\delta_1d_2$.

We next introduce the raising and lowering operators used to compute
these adjoints. Let $(\cdot)_+$, $(\cdot)_0$, and $(\cdot)_-$ denote the
projections of $\g(A)=\g(A)^-\oplus\h\oplus\n$ onto
$\n$, $\h$, and $\g(A)^-$, respectively, and let
$(\cdot)_{\leq0}=(\cdot)_0+(\cdot)_-$.
Choose an orthonormal basis in each positive root space, and let
$\{u_a\}_{a\in\mathcal A}$ denote the union of these bases.
Each $u_a$ is homogeneous. Define
\[
 F_xz=[x^*,z]_+,\qquad F_a=F_{u_a},\qquad E_az=[u_a,z],
 \qquad \epsilon_a\xi=u_a\wedge\xi.
\]
Here $F_x$ is conjugate-linear in $x$. Extend $F_a$ and $E_a$
as exterior derivations of degree zero. Thus, for example,
\[
 F_a(x\wedge y)=F_ax\wedge y+x\wedge F_ay.
\]
Their adjoints on exterior powers are induced by their adjoints
on $\n$. This follows by expanding the determinant pairing;
equivalently, the adjoint of the operator
$F_a\otimes1+1\otimes F_a$ is
$F_a^\dagger\otimes1+1\otimes F_a^\dagger$, and both preserve
the alternating tensors. We use the same notation for these
induced operators.
We use $[F_a,d_2]$ for
$F_a|_{C_1}d_2-d_2F_a|_{C_2}$.

\begin{proposition}\label{prop:ce-codifferential}
The adjoints and the two-chain Laplacian are
\begin{equation}\label{eq:ce-adjoint}
 \begin{aligned}
 \delta_1&=\sum_a\epsilon_aF_a,\\
 \delta_2(x\wedge y)&=\delta_1x\wedge y-x\wedge\delta_1y,\\
 \Delta_2&=\sum_a E_aF_a+\sum_a\epsilon_a[F_a,d_2].
 \end{aligned}
\end{equation}
\end{proposition}
\begin{proof}
Jacobi and the anti-involution give, for homogeneous complex
vectors,
\begin{equation}\label{eq:metric-jacobi}
 \langle[x,y],z\rangle
 =\langle y,F_xz\rangle-\langle x,F_yz\rangle.
\end{equation}
To verify \eqref{eq:metric-jacobi}, suppose first that $x,y,z$
have degrees $\alpha,\beta,\alpha+\beta$, respectively.
Then $[x,z^*]=-(F_xz)^*$ and $[y,z^*]=-(F_yz)^*$.
Jacobi gives
\begin{align*}
 \langle[x,y],z\rangle
 &=\rho\bigl([x,[y,z^*]]-[y,[x,z^*]]\bigr)\\
 &=-\langle x,F_yz\rangle+\langle y,F_xz\rangle.
\end{align*}
In all other homogeneous degrees, the three terms in
\eqref{eq:metric-jacobi} vanish by orthogonality. The identity
therefore holds for arbitrary vectors by linearity in $x,y$
and conjugate-linearity in $z$.

Using the determinant metric on $C_2$, we obtain
\begin{align*}
 \left\langle x\wedge y,\sum_a u_a\wedge F_az\right\rangle
 &=\sum_a\bigl(\langle x,u_a\rangle\langle y,F_az\rangle
          -\langle x,F_az\rangle\langle y,u_a\rangle\bigr)\\
 &=\langle y,F_xz\rangle-\langle x,F_yz\rangle
  =\langle d_2(x\wedge y),z\rangle.
\end{align*}
The second equality uses the conjugate-linearity of $F_x$ in
$x$ together with conjugate-linearity in the second argument
of the metric. Thus the first formula in \eqref{eq:ce-adjoint}
holds, with no additional factor.

The second identity is the exterior analogue of the first. Pair
$\delta_1x\wedge y-x\wedge\delta_1y$ against a decomposable
three-chain $r\wedge s\wedge t$. Expanding the determinant and using
the formula just proved gives
\begin{align*}
 &\langle r\wedge s\wedge t,
             \delta_1x\wedge y-x\wedge\delta_1y\rangle\\
 &\quad=\langle[r,s],x\rangle\langle t,y\rangle
          -\langle[r,t],x\rangle\langle s,y\rangle
          +\langle[s,t],x\rangle\langle r,y\rangle\\
 &\qquad\ -\langle[r,s],y\rangle\langle t,x\rangle
          +\langle[r,t],y\rangle\langle s,x\rangle
          -\langle[s,t],y\rangle\langle r,x\rangle\\
 &\quad=\langle d_3(r\wedge s\wedge t),x\wedge y\rangle.
\end{align*}
This proves the formula for $\delta_2$. Moving $x$ past the
left wedge factor $u_a$ also gives
$\delta_2=\sum_a\epsilon_aF_a$ on $C_2$.

The boundary formula gives, on a decomposable two-chain,
\begin{align*}
 d_3(u_a\wedge x\wedge y)
 &=[u_a,x]\wedge y-[u_a,y]\wedge x+[x,y]\wedge u_a\\
 &=E_a(x\wedge y)-\epsilon_a d_2(x\wedge y).
\end{align*}
Therefore $d_3\epsilon_a+\epsilon_a d_2=E_a$ on $C_2$, and
\begin{align*}
 \Delta_2
 &=\sum_a(d_3\epsilon_aF_a+\epsilon_aF_ad_2)\\
 &=\sum_aE_aF_a+\sum_a\epsilon_a(F_ad_2-d_2F_a).
\end{align*}
This is the final formula in \eqref{eq:ce-adjoint}.

For a homogeneous vector of degree $\gamma$, a nonzero $F_a$
requires a positive root $\deg u_a$ componentwise bounded by
$\gamma$. There are only finitely many such degrees, and each
has a finite-dimensional root space. All displayed sums are
therefore finite. The adjoints are algebraic maps between the
finite-dimensional homogeneous spaces, so no completion is used.
\end{proof}

For selfadjoint operators $A$ and $B$ on a finite-dimensional Hermitian
space, we write $A\geq B$ if
\[
 \langle(A-B)z,z\rangle\geq0
 \qquad\text{for every }z.
\]
Thus $A\geq c\,\mathrm{Id}$ means
$\langle Az,z\rangle\geq c\|z\|^2$ for every $z$.

For a real weight $\nu$, extended complex linearly to $\h$,
define $G_\nu^\alpha$ on $\n_\alpha$ by
\[
 \langle G_\nu^\alpha x,y\rangle=\nu([x,y^*]).
\]
The finite-dimensional positive definite metric determines
$G_\nu^\alpha$ uniquely. Its defining form is Hermitian, so
the operator is selfadjoint. It depends only on $\nu|_{\h'}$
and is real-linear in $\nu$. In particular,
$G_\rho^\alpha=\mathrm{Id}$, and
\[
 \langle G_\nu^\alpha x,x\rangle
 =\sum_i\nu(h_i)B_{i,\alpha}(x,x).
\]
By Corollary~\ref{cor:charge-operator-radical}, every summand
is nonnegative when $\nu(h_i)\geq0$ on the support of
$\alpha$; the other coordinate forms are zero. Hence, if $\nu(h_i)\geq0$ for every
$i\in\operatorname{supp}\alpha$, then
$G_\nu^\alpha$ is positive semidefinite. Let
$G_\nu=\bigoplus_\alpha G_\nu^\alpha$ on $\n$, and write
$\mathcal G_\nu$ for the induced operator on $C_2$:
\[
 \mathcal G_\nu(x\wedge y)
 =G_\nu^\alpha x\wedge y+x\wedge G_\nu^\beta y
 \qquad(x\in\n_\alpha,\ y\in\n_\beta).
\]
This is the restriction of $G_\nu\otimes1+1\otimes G_\nu$
to the exterior square, so the definition also covers repeated
factor degrees.

We will need the failure of $F_a$ to commute with $d_2$.
For $x,y\in\n$, Jacobi expands $[u_a^*,[x,y]]$ as
$[[u_a^*,x],y]+[x,[u_a^*,y]]$. The positive components of
the two inner brackets give $d_2F_a(x\wedge y)$. After
subtracting them, one obtains
\begin{equation}\label{eq:lowering-defect}
 [F_a,d_2](x\wedge y)
 =[[u_a^*,x]_{\leq0},y]_+
  +[x,[u_a^*,y]_{\leq0}]_+.
\end{equation}
Let $K_0$ and $K_-$ be the Cartan and negative-root parts of
$\sum_a\epsilon_a[F_a,d_2]$. For homogeneous
$x\in\n_\alpha$ and $y\in\n_\beta$, the Cartan part is
\[
 K_0(x\wedge y)
 =-G_\beta^\alpha x\wedge y-x\wedge G_\alpha^\beta y.
\]
For the first contribution, a Cartan bracket can occur only
when $\deg u_a=\alpha$. It is
$[[u_a^*,x],y]=-\beta([x,u_a^*])y$. Since
\[
 \sum_{\deg u_a=\alpha}\beta([x,u_a^*])u_a
 =\sum_{\deg u_a=\alpha}
      \langle G_\beta^\alpha x,u_a\rangle u_a
 =G_\beta^\alpha x,
\]
left wedge multiplication and summation give the first term
of $K_0$. The second Cartan bracket occurs when
$\deg u_a=\beta$; moving its left wedge factor past $x$
gives the second term with the same minus sign.
For each homogeneous wedge, both $K_0$ and $K_-$ are finite sums: a
Cartan contribution has $\deg u_a=\alpha$ or $\beta$, and a
negative contribution followed by positive projection has
$\deg u_a<\alpha+\beta$.

\section{A Bochner identity for two-chains}
\label{sec:trace-bochner}

Define $T_a=F_a^\dagger-E_a$ on $\n$ and extend it as an
exterior derivation. For $\delta=\deg u_a$ and a positive root
$\eta$, the restriction $F_a^\dagger|_{\n_\eta}$ is the adjoint of
$F_a:\n_{\eta+\delta}\to\n_\eta$, with an absent root space
understood to be zero. These are maps between finite-dimensional
spaces, so taking the adjoint preserves the algebraic direct sum.
The one-chain operator $-\sum_aT_aF_a$ is determined by a
finite-rank trace, and its two-chain action is compared with $K_-$.

\subsection{A trace cocycle}
Let $\mathfrak b^-=\h\oplus\g^-$, with projections
$P_+$ and $P_{\leq0}$ for $\g=\n\oplus\mathfrak b^-$, and define
\begin{equation}\label{eq:polarization-trace-cocycle}
 c(x,y)=\operatorname{Tr}_{\n}
 \bigl(P_+\ad xP_{\leq0}\ad yP_+-P_+\ad yP_{\leq0}\ad xP_+\bigr).
\end{equation}

\begin{lemma}\label{lemma:trace-cocycle-coboundary}
The traces in \eqref{eq:polarization-trace-cocycle} are
finite-rank traces. They define a degree-zero two-cocycle,
and for opposite nonzero root degrees,
\begin{equation}\label{eq:trace-coboundary}
 c(x,y)=2\rho([x,y]).
\end{equation}
\end{lemma}
\begin{proof}
There are two points to prove: first that $c$ is a degree-zero
cocycle, and then that its value on opposite root spaces is
$2\rho([x,y])$. If $x$ has positive root degree $\beta$, the block of
$\ad x$ from $\mathfrak b^-$ to $\n$ is supported on $\h$
and the finitely many $\g_{-\alpha}$ with $\beta-\alpha>0$.
Its opposite off-diagonal block is zero, since the bracket of
two positive-degree elements is again positive. For a negative
root vector the roles of the two blocks are reversed. A Cartan
element preserves both summands. Every element of $\g$ is a
finite sum of homogeneous elements, so all its off-diagonal
adjoint blocks have finite rank. Their products in
\eqref{eq:polarization-trace-cocycle} therefore have ordinary
algebraic finite-rank traces.

The operators with finite-rank off-diagonal blocks form an
associative algebra. For such an operator $X$, write
$X_{+0}=P_+XP_{\leq0}$ and $X_{0+}=P_{\leq0}XP_+$. Let
$D(X)=[P_+,X]$. Then $D$ is a derivation, $D(X)$ is finite
rank, and its diagonal blocks are zero. The block computation,
using cyclicity for the finite-rank rectangular products, gives
\[
 \operatorname{Tr}_{\n}(X_{+0}Y_{0+}-Y_{+0}X_{0+})
 =\operatorname{Tr}_{\g}(D(X)Y).
\]
More explicitly,
\[
 \operatorname{Tr}(D(X)Y)+\operatorname{Tr}(D(Y)X)
 =\operatorname{Tr}D(XY)=0,
\]
so this expression is alternating. Cyclicity of finite-rank
trace and the Leibniz rule also give
\[
 \sum_{\mathrm{cyc}}\operatorname{Tr}(D(X)[Y,Z])
 =\operatorname{Tr}(D(XYZ)-D(XZY))=0.
\]
Expanding $D([X,Y])=[D(X),Y]+[X,D(Y)]$ gives
\begin{align*}
 &\operatorname{Tr}(D([X,Y])Z)\\
 &\qquad=\operatorname{Tr}(D(X)[Y,Z])
          +\operatorname{Tr}(D(Y)[Z,X]).
\end{align*}
Its cyclic sum is twice the preceding zero sum. This is the
two-cocycle identity. Applying it to the adjoint representation
proves that $c$ is a cocycle on $\g$. A finite-rank homogeneous
operator of nonzero degree has zero trace, so $c$ has degree
zero. Also $D(\ad h)=0$, whence $c(h,x)=0$.

We identify the cocycle first on simple root vectors. The only
crossing of $\ad f_j$ from $\n$ to $\mathfrak b^-$ is
$e_j\mapsto-h_j$. A higher positive degree cannot become a
negative degree upon subtracting $\alpha_j$, and the only
positive space supported on the single color $j$ is
$\C e_j$. Applying $\ad e_i$ to $-h_j$ gives $a_{ji}e_i$.
The resulting operator has rank at most one and vanishes when $a_{ji}=0$.
Its trace is $2$ if $i=j$ and zero otherwise. The other term in
\eqref{eq:polarization-trace-cocycle} vanishes here. Thus
$c(e_i,f_j)=2\delta_{ij}$.

Define a linear functional $\ell$ on $\g$ by
$\ell|_{\h}=2\rho$ and $\ell(\g_\alpha)=0$ for
$\alpha\ne0$, and set
\[
 b(x,y)=c(x,y)-\ell([x,y]).
\]
Jacobi shows that $(x,y)\mapsto\ell([x,y])$ is a
two-cocycle. Therefore $b$ is a degree-zero two-cocycle with
$b(h,x)=0$ and $b(e_i,f_j)=0$.

We prove that $b(x,y)=0$ for $x\in\n_\gamma$ and
$y\in\g_{-\gamma}$ by induction on $\height(\gamma)$.
The height-one case is the equality just obtained. At larger
height, the fact that $\n$ is generated by the $e_i$, together
with Jacobi, expresses $x$ as a sum of brackets $[e_i,x_i]$
with $x_i\in\n_{\gamma-\alpha_i}$. The cocycle identity gives
\[
 b([e_i,x_i],y)
 =b(e_i,[x_i,y])-b(x_i,[e_i,y]).
\]
The first term is zero because
$[x_i,y]\in\g_{-\alpha_i}=\C f_i$. The second is zero
by induction, since its two arguments have opposite degrees
of smaller positive height. Hence $b(x,y)=0$, proving
\eqref{eq:trace-coboundary}. This induction uses only generation
of the positive part and the simple-root relations.
\end{proof}

\subsection{The one-chain operator}
For arbitrary complex vectors $x,y\in\n$, adjointness and
\eqref{eq:metric-jacobi} give
\begin{equation}\label{eq:T-pairing}
 \begin{aligned}
 \langle T_bx,y\rangle
 &=\langle x,F_by\rangle-\langle[u_b,x],y\rangle\\
 &=\langle u_b,F_xy\rangle.
 \end{aligned}
\end{equation}
The right side is linear in $x$ and conjugate-linear in $y$,
as required: $F_x$ is conjugate-linear in $x$, and the second
argument of the Hermitian form is conjugate-linear.

\begin{lemma}\label{lemma:one-chain-trace-identity}
On $\n_\gamma$,
\[
 -\sum_aT_aF_a=G_{2\rho-\gamma}^{\gamma}.
\]
\end{lemma}
\begin{proof}
Let $x,y\in\n_\gamma$. In $c(x,y^*)$, the second term of
\eqref{eq:polarization-trace-cocycle} is zero because
$P_{\leq0}\ad xP_+=0$. The first term can pass through either
a negative root space or the Cartan.

Write $\alpha=\deg u_a$ and $\beta=\gamma-\alpha$. For the
negative-root contribution, $\beta$ must be a positive root. The
two maps whose composition enters the trace are
\[
 \n_\alpha\xrightarrow{\ \ad y^*\ }\g_{-\beta}
           \xrightarrow{\ \ad x\ }\n_\alpha .
\]
In particular $[x,u_b^*]$ has positive degree $\alpha$ whenever
$\deg u_b=\beta$. The anti-involution gives
\[
 [y^*,u_a]=(F_ay)^*
 =\sum_b\overline{\langle F_ay,u_b\rangle}\,u_b^*.
\]
The contributing indices satisfy
$\deg u_a+\deg u_b=\gamma$, and $[x,u_b^*]=-F_bx$.
Thus the trace through the negative root spaces is
\[
 -\sum_{a,b}\overline{\langle F_ay,u_b\rangle}
                    \langle F_bx,u_a\rangle.
\]
On the other hand, \eqref{eq:T-pairing} and expansion in the
orthonormal basis give
\begin{align*}
 \langle T_bF_bx,y\rangle
 &=\langle u_b,F_{F_bx}y\rangle\\
 &=\sum_a\langle F_bx,u_a\rangle\langle u_b,F_ay\rangle.
\end{align*}
Here conjugate-linearity of $F_z$ in $z$ is canceled by
conjugate-linearity in the second argument of the form.
Summing over $b$ shows that the negative-root trace equals
$\langle-\sum_bT_bF_bx,y\rangle$. The sums are finite because
both positive factor degrees are bounded by $\gamma$.

For the Cartan contribution the two maps are
$\n_\gamma\xrightarrow{\ad y^*}\h'\xrightarrow{\ad x}\n_\gamma$.
Their composition has rank at most one:
\[
 v\longmapsto[y^*,v]=-[v,y^*]
 \longmapsto[x,-[v,y^*]]=\gamma([v,y^*])x.
\]
The trace of an operator $v\mapsto\ell_0(v)x$ is
$\ell_0(x)$, so this contribution is $\gamma([x,y^*])$.
Consequently
\[
 c(x,y^*)=\left\langle-\sum_bT_bF_bx,y\right\rangle
                 +\gamma([x,y^*]).
\]
Equation~\eqref{eq:trace-coboundary} now yields
\[
 \left\langle-\sum_bT_bF_bx,y\right\rangle
 =(2\rho-\gamma)([x,y^*])
 =\langle G_{2\rho-\gamma}^\gamma x,y\rangle.
\]
Nondegeneracy of the metric proves the operator identity.
\end{proof}

\subsection{The two-chain identity}
\begin{lemma}\label{lemma:negative-defect-cancellation}
On $C_2$,
\[
 K_-(x\wedge y)
 =\sum_b\bigl(T_bx\wedge F_by+F_bx\wedge T_by\bigr).
\]
\end{lemma}
\begin{proof}
For $x\in\n$, define
\[
 r_{ab}(x)=\langle u_b,F_xu_a\rangle
          =\overline{\langle F_xu_a,u_b\rangle}.
\]
This coefficient is linear in $x$. The anti-involution and
\eqref{eq:T-pairing} give, respectively,
\[
 [u_a^*,x]_-=(F_xu_a)^*=\sum_b r_{ab}(x)u_b^*,
 \qquad T_bx=\sum_a r_{ab}(x)u_a.
\]
Substitution in the first negative-root term of
\eqref{eq:lowering-defect} gives
\begin{align*}
 \sum_a u_a\wedge[[u_a^*,x]_-,y]_+
 &=\sum_{a,b}r_{ab}(x)u_a\wedge F_by\\
 &=\sum_bT_bx\wedge F_by.
\end{align*}
For the other term, $[x,u_b^*]_+=-F_bx$, so
\begin{align*}
 \sum_a u_a\wedge[x,[u_a^*,y]_-]_+
 &=-\sum_{a,b}r_{ab}(y)u_a\wedge F_bx\\
 &=-\sum_bT_by\wedge F_bx
  =\sum_bF_bx\wedge T_by.
\end{align*}
For $x\in\n_\alpha$ and $y\in\n_\beta$, a nonzero term in the
first double sum requires $\deg u_a=\alpha+\deg u_b$ and
$0<\deg u_b<\beta$. In the second sum the same conditions hold
with $\alpha,\beta$ interchanged. These bounds and the finite
dimensions of root spaces justify both rearrangements. Adding the
two expressions proves the assertion.
\end{proof}

\begin{theorem}\label{thm:coordinate-bochner}
On $C_{2,\gamma}$,
\begin{equation}\label{eq:coordinate-bochner}
 \Delta_{2,\gamma}
 =\sum_aF_a^\dagger F_a+\mathcal G_{2\rho-\gamma}.
\end{equation}
Here $F_a^\dagger F_a$ is the composition of the exterior
operator $F_a:C_{2,\gamma}\to C_{2,\gamma-\deg u_a}$
with its adjoint. In particular,
\[
 \left\langle\sum_aF_a^\dagger F_a z,z\right\rangle
 =\sum_a\|F_a z\|^2\geq0
 \qquad(z\in C_{2,\gamma}).
\]
\end{theorem}
\begin{proof}
By \eqref{eq:ce-adjoint} and $E_a=F_a^\dagger-T_a$,
\[
 \Delta_2=\sum_aF_a^\dagger F_a-\sum_aT_aF_a+K_0+K_-.
\]
Expanding the composition of the two exterior derivations gives
\begin{align*}
 T_aF_a(x\wedge y)
 ={}&T_aF_ax\wedge y+x\wedge T_aF_ay\\
   &+T_ax\wedge F_ay+F_ax\wedge T_ay.
\end{align*}
The sum of the last two terms over $a$ equals $K_-(x\wedge y)$.
The minus sign in $-\sum_aT_aF_a$ therefore cancels this contribution
against $+K_-$ by
Lemma~\ref{lemma:negative-defect-cancellation}. If the
degrees of $x,y$ are $\alpha,\beta$, respectively,
Lemma~\ref{lemma:one-chain-trace-identity} and the formula
for $K_0$ leave
\[
 (G_{2\rho-\alpha}^\alpha-G_\beta^\alpha)x\wedge y
 +x\wedge(G_{2\rho-\beta}^\beta-G_\alpha^\beta)y
 =\mathcal G_{2\rho-\gamma}(x\wedge y),
\]
where $\gamma=\alpha+\beta$. This proves
\eqref{eq:coordinate-bochner} on decomposable homogeneous
wedges. Such wedges span $C_{2,\gamma}$, so the identity
holds on the whole space. All rearrangements are of finite sums.
\end{proof}

\section{Second homology and defining relations}
\label{sec:completion}

\begin{corollary}\label{cor:antidominant-vanishing}
Let $\gamma\in Q_+\setminus\{0\}$. If $\gamma(h_i)\leq0$ on the
support of $\gamma$, then
\[
 \Delta_{2,\gamma}\geq4\,\mathrm{Id},
 \qquad H_2(\n,\C)_\gamma=0.
\]
\end{corollary}
\begin{proof}
For every positive root degree $\alpha\leq\gamma$, its
support is contained in the support of $\gamma$. The hypothesis
therefore gives $-\gamma(h_i)\geq0$ on the support of
$\alpha$. Coordinate positivity implies
\[
 G_{2\rho-\gamma}^\alpha
 =2\,\mathrm{Id}+G_{-\gamma}^\alpha
 \geq2\,\mathrm{Id}.
\]
Let
\[
 V_\gamma=\bigoplus_{0<\alpha\leq\gamma}\n_\alpha,
 \qquad G=G_{2\rho-\gamma}|_{V_\gamma}.
\]
The sum defining $V_\gamma$ is finite, and the root spaces are
orthogonal. Thus $G\geq2\,\mathrm{Id}$ on $V_\gamma$, and
\[
 G\otimes1+1\otimes G\geq4\,\mathrm{Id}
 \quad\text{on }V_\gamma\otimes V_\gamma.
\]
This operator preserves the alternating tensors and total root
degree. Under the isometric identification
\[
 x\wedge y\longmapsto
 \frac{x\otimes y-y\otimes x}{\sqrt2},
\]
its restriction to the degree-$\gamma$ part of
$\bigwedge^2V_\gamma$ is $\mathcal G_{2\rho-\gamma}$ on
$C_{2,\gamma}$. Hence
$\mathcal G_{2\rho-\gamma}\geq4\,\mathrm{Id}$ there.
This argument includes wedges whose two factors have the same
root degree. The sum of squares in
\eqref{eq:coordinate-bochner} is nonnegative, so
$\Delta_{2,\gamma}\geq4\,\mathrm{Id}$; equivalently,
\[
 \langle\Delta_{2,\gamma}z,z\rangle\geq4\|z\|^2
 \qquad(z\in C_{2,\gamma}).
\]

Each homology class has a unique representative in
$\ker d_2\cap\ker\delta_2$: the degree-$\gamma$ chain spaces are
finite dimensional, $d_2d_3=0$, and orthogonality to
$\operatorname{im}d_3$ is equivalent to belonging to
$\ker d_3^\dagger=\ker\delta_2$. For such a representative $z$,
\[
 4\|z\|^2\leq\langle\Delta_2z,z\rangle
 =\|d_2z\|^2+\|\delta_2z\|^2=0.
\]
Hence $H_2(\n,\C)_\gamma=0$. All spaces and adjoints here are
taken in the single degree $\gamma$.
\end{proof}

\begin{proof}[Proof of Theorem~\ref{thm:main}]
Let $N=\s(A)^+$, $J=I(A)^+$, and let
$q:N\to\n=N/J$ be the quotient map. Suppose that $I(A)\ne0$.
By Lemma~\ref{lem:primitive-first-relation}, there is a positive
degree $\gamma$ of least height with $J_\gamma\ne0$, and
$\gamma(h_i)\leq0$ for every $i$. Corollary~\ref{cor:antidominant-vanishing} gives
$H_2(\n,\C)_\gamma=0$. The key point is that before this first
additional relation appears, the quotient does not alter the two- or
three-chain spaces of total degree $\gamma$.

For $k=1,2,3$, write
\[
 C^N_{k,\gamma}=(\bigwedge^kN)_\gamma,
 \qquad
 q_k=(\bigwedge^kq)|_{C^N_{k,\gamma}}:
 C^N_{k,\gamma}\longrightarrow C_{k,\gamma}.
\]
Let $d_2^N:C^N_{2,\gamma}\to C^N_{1,\gamma}$ and
$d_3^N:C^N_{3,\gamma}\to C^N_{2,\gamma}$ be the
Chevalley--Eilenberg boundaries, given by the bracket formulas
of Section~\ref{sec:ce-preliminaries} with $N$ in place of $\n$.
Jacobi gives $d_2^Nd_3^N=0$. Since $q$ is a Lie algebra
homomorphism, the induced maps commute with these boundaries:
\[
 q_1d_2^N=d_2q_2,
 \qquad q_2d_3^N=d_3q_3.
\]

Minimality of $\gamma$ makes $q$ an isomorphism on every
positive homogeneous component of smaller height. Every factor of a
wedge of total degree $\gamma$ with at least two factors has smaller
height, so $q_2$ and $q_3$ are isomorphisms. The map $q_1$, by
contrast, has kernel $J_\gamma$.

Choose $0\ne x\in J_\gamma$. The ideal $J$ has no component
of height one: if $ce_i\in J$, then
$ch_i=[ce_i,f_i]\in I(A)\cap\h=0$, and hence $c=0$.
Therefore $\height(\gamma)\geq2$. Since $N$ is generated by
the $e_i$, every homogeneous component of height at least two lies
in $[N,N]$. Hence there is $z\in C^N_{2,\gamma}$ with
$d_2^Nz=x$.

The equality $d_2q_2z=q_1x=0$ shows that $q_2z$ is a two-cycle.
Since $H_2(\n,\C)_\gamma=0$, there is
$w\in C_{3,\gamma}$ such that $q_2z=d_3w$.
Lift $w$ to $\widetilde w\in C^N_{3,\gamma}$ using $q_3$.
Then
\[
 q_2(z-d_3^N\widetilde w)
 =q_2z-d_3q_3\widetilde w=0.
\]
Injectivity of $q_2$ gives $z=d_3^N\widetilde w$, and hence
\[
 x=d_2^Nz=d_2^Nd_3^N\widetilde w=0,
\]
contrary to the choice of $x$.
Thus $J=0$. The anti-involution gives $I(A)^-=0$, and
$I(A)\cap\h=0$ by definition. Hence $I(A)=0$.
The argument applies componentwise when $A$ is disconnected.
\end{proof}

\begin{remark}
The preceding argument is the least-degree form of the usual
transgression for
$0\to J\to N\to\n\to0$, which maps $H_2(\n,\C)$ to
$J/[N,J]$. In the first positive degree $\gamma$ with
$J_\gamma\ne0$, one has $[N,J]_\gamma=0$, so the direct boundary
lifting above contains exactly the part of the transgression needed
for the proof.
\end{remark}

\begin{remark}\label{rem:kitchloo-comparison}
After the Chevalley automorphism, Proposition~\ref{prop:charge-unitary-cyclic}
gives positive definite contravariant Hermitian forms on the simple
dominant integral modules considered here. Appendix~B of
\cite{Kitchloo2009} states that for nonsymmetrizable $A$ a highest-weight
representation of $K(A)$ ``need not be unitary'' and then discusses
irreducible highest-weight modules \cite[p.~1224]{Kitchloo2009}. The
published sentence does not explicitly restrict to irreducibles, and
passing from the algebraic form used here to group-level unitarity
requires an integration statement. We mention the comparison only for
context; it is not used in the proof. The erratum
\cite{KitchlooErratum} does not discuss Appendix~B.
\end{remark}

\section*{Acknowledgment}
OpenAI's ChatGPT was used for mathematical exploration and editorial
assistance. The authors checked the final arguments and are responsible
for the contents of the paper. This work is partially supported by the National Natural Science Foundation of China  grant No. 12671036. Y. Yang is partially supported by the Simons Foundation Award No.~918096.

\end{document}